\documentclass{amsart}

\usepackage[utf8]{inputenc}
\usepackage{amsmath,amssymb,amsthm,units, stmaryrd,stackrel,relsize,bm}
\usepackage{tikz}
\usepackage{mathdots}
\usepackage{enumitem}

\newtheorem{theorem}{Theorem}

\newtheorem{lemma}[theorem]{Lemma}

\newtheorem{claim}[theorem]{Claim}
\newtheorem{corollary}[theorem]{Corollary}
\newtheorem{proposition}[theorem]{Proposition}
\newtheorem{question}[theorem]{Question}

\theoremstyle{definition}
\newtheorem{definition}[theorem]{Definition}

\theoremstyle{remark}

\usepackage[
    colorlinks=true, 
    citecolor=red,
    linkcolor=blue,
    urlcolor=blue]{hyperref}

\newcommand\kp{{\mathsf{KP}}}

\newcommand\Ord{{\mathsf{Ord}}}

\newcommand\cof{{\text{cof}}\,}

\newcommand\ca{{\mathsf{CA}_0}}

\newcommand\atr{{\mathsf{ATR}_0}}

\makeatletter
\def\Ddots{\mathinner{\mkern1mu\raise\p@
\vbox{\kern7\p@\hbox{.}}\mkern2mu
\raise4\p@\hbox{.}\mkern2mu\raise7\p@\hbox{.}\mkern1mu}}
\makeatother
\numberwithin{equation}{section}

\usetikzlibrary{arrows,positioning} 
\tikzset{
    >=stealth',
    punkt/.style={
           rectangle,
           rounded corners,
           draw=black, very thick,
           text width=6.5em,
           minimum height=2em,
           text centered},
    pil/.style={
           ->,
           thick,
           shorten <=2pt,
           shorten >=2pt,}
}

\begin{document}
\title{Beta-models in the constructible hierarchy}
\author{J. P. Aguilera}
\author{N. Greenberg}
\date{\today}
\clearpage
\setcounter{page}{1}
\maketitle
\begin{abstract}
It is commonly known that if $\alpha$ is an ordinal such that $L_\alpha$, the $\alpha$th level of G\"odel's constructible hierarchy, satisfies ``every set is countable,'' then $\alpha$ is a limit of admissible ordinals if and only if $L_\alpha$ satisfies Mostowski's Axiom $\beta$, i.e., that every wellorder is isomorphic to an ordinal. However, this equivalence does not hold for arbitrary $\alpha$.

In this article, an unconditional characterization is given of the ordinals $\alpha$ for which  $L_\alpha$ satisfies Axiom $\beta$.
As a consequence, it is shown that $\beta$-models of $V = L$ satisfy both a seemingly stronger, uniform version of Axiom $\beta$, as well as a weak version of admissibility.
\end{abstract}

\section{Introduction}\label{SectIntro}
Mostowski's \textit{Collapsing Theorem} \cite{Mo49} is a fundamental tool in mathematical logic. It asserts that if $E$ is an extensional, well-founded relation on a class~$M$ in which every element has a set of predecessors (as opposed to a proper class), then $(M,E)$ is isomorphic to a structure of the form $(N, \in)$, where~$N$ is a transitive class. When working with small sets satisfying fragments of Zermelo-Fraenkel set theory, it is typically considered in the form of \textit{Axiom $\beta$} (see e.g., Barwise \cite{Ba75}), and is restricted to set-size relations:

\begin{definition}
    Let~$E$ be a binary relation on a set~$A$. A \emph{collapse function} for~$E$ is a function~$f$ defines on~$A$  satisfying, for all~$x\in A$, 
    \[
        f(x) = \left\{ f(y)  \,:\,  yEx   \right\}. 
    \]
    \emph{Axiom~$\beta$} states: if $(A,E)$ is a wellfounded then it has a collapse function. 
\end{definition}

A consequence of Axiom $\beta$, equivalent to it in our cases of interest, states that every wellordering  (wellfounded linear ordering) is isomorphic to an ordinal. 
This statement is important because it allows us to express wellfoundedness both in a universal manner (``every subset has a least element'') and in an existential manner (``there is an isomorphism to an ordinal''). In particular, this implies that wellfoundedness is absolute between models of set theory with the same ordinals, a central fact with applications across many areas of logic. In set theory, this fact is behind absoluteness phenomena such as Shoenfield's theorem (see e.g., Kanamori \cite{Ka08}). In reverse mathematics, it is used to define set-theoretic reformulations of the systems $\atr$ and $\Pi^1_1{-}\ca$ (see e.g., Simpson \cite{Simpson}). A central fact behind many important results and/or proofs in higher recursion theory and descriptive set theory is the fact that $L_{\omega_1^{ck}}$ does not satisfy Axiom $\beta$, where $\omega_1^{ck}$ denotes the Church-Kleene ordinal. In recent years, the axiom in itself has been a focus of study e.g., in work of Frittaion and Genovesi \cite{FrGe}, and has been used as a central tool in proof-theoretic studies, e.g., by J\"ager \cite{Jae22} and by Jeon, Lutz, Pakhomov and Walsh \cite{JLPW}.

Recall G\"odel's constructible hierarchy given by $L_0 = \varnothing$, $L_{\alpha+1} = $ all sets definable over $L_\alpha$ (with parameters), and $L_\lambda = \bigcup_{\alpha<\lambda} L_\alpha$ at limit stages.
The purpose of this article is to address the following simple question: 
\begin{question}
For which $\alpha$ does $L_\alpha$ satisfy Axiom $\beta$?
\end{question}
Models of set theory which satisfy Axiom $\beta$ are called \emph{$\beta$-models.} We shall show, as a consequence of our analysis, that $\beta$-models of $V = L$ all satisfy a weak version of admissibility.
Recall that an ordinal $\alpha$ is said to be \emph{admissible} if $L_\alpha$ is a model of $\kp$, Kripke-Platek set theory. 

It is a common misconception that $L_\alpha\models$ Axiom $\beta$ if and only if $\alpha$ is a limit of admissible ordinals. 
Indeed, it is not too hard to show that if $\alpha$ is a limit of admissible ordinals, then $L_\alpha$ is a $\beta$-model, and the equivalence does indeed hold if one assumes that $L_\alpha$ satisfies ``every set is countable,'' an assumption made implicitly or explicitly in certain contexts such as in reverse mathematics (see Simpson \cite{Simpson}).
 
While the equivalence is not true in general, counterexamples appear rather high in the constructible hierarchy. Over $\kp$, the existence of a $\beta$-model $L_\alpha$ which is not a union of admissible sets implies the consistency of second-order arithmetic. In fact, it is equivalent to (parameter-free) $\Sigma^0_4$-determinacy, a fact which follows from our characterization and the main result in Aguilera \cite{AgSigma04}.

Our characterization makes use of the notion of \textit{effective cardinals} from \cite{AgSigma04}.
\begin{definition}
The sequence $\eta_\alpha$ is defined as follows: $\eta_0 = \omega$; $\eta_{\alpha+1}$ is defined as the supremum of ordertypes of wellorders which are $\Sigma_1$-definable over $L_{\eta_\alpha}$ (with parameters). At limit stages, $\eta_\lambda$ is defined as the supremum of $\eta_\alpha$ for $\eta<\lambda$. We call the ordinals $\eta_\alpha$ \textit{effective cardinals} or \textit{eta-numbers}.
\end{definition}

The idea of eta-numbers is that each $\eta_{\alpha+1}$ is the supremum of lengths of wellorderings of $\eta_\alpha$ which are effectively definable (so-called \textit{$\eta_\alpha$-recursively enumerable}, or \textit{$\eta_\alpha$-r.e.}), in analogy to how each cardinal $\aleph_{\alpha+1}$ is the supremum of lengths of all wellorderings of $\aleph_\alpha$. Here and throughout, we use the terminology ``$\xi$-r.e.'' in this sense to refer to $\Sigma_1$-definable sets (from parameters), without demanding any closure properties of $\xi$. 
Every admissible ordinal is an eta-number, but the converse fails. The least inadmissible successor eta-number occurs between $\sigma^1_1$, the least $\Sigma^1_1$-reflecting ordinal, and its successor admissible, by a theorem of Gostanian~\cite{Go79}.

The main theorem is:
\begin{theorem}\label{TheoremMain}
Let $\alpha$ be an ordinal.
The following are equivalent:
\begin{enumerate}
\item $L_\alpha$ is a $\beta$-model;
\item $\alpha$ is a limit of effective cardinals.
\end{enumerate}
\end{theorem}

Our proof draws some inspiration from work of Gostanian \cite{Go79} and Abramson and Sacks \cite{AbSa76} on $\alpha$-r.e.~wellorderings which in turn goes back to earlier unpublished work of Friedman. It relies on techniques from admissible recursion theory and Jensen's fine structure theory \cite{Je72}.
The proof also yields some more information which might not be immediately apparent from the statement of the theorem, such as under what conditions inadmissible eta-numbers arise. It also yields the fact that Axiom $\beta$ implies a seemingly stronger, uniform formulation over transitive models of $V = L$. Namely:

\begin{definition}
\textit{Strong Axiom $\beta$} asserts the following: suppose $\{E_i : i\in I\}$ is a family of binary relations on sets $A_i$. Then there is a function~$F$ such that for all $i\in I$:
\begin{itemize}
    \item If $(A_i,E_i)$ is wellfounded, then $F(i)$ is a collapsing function for~$E_i$. 
    \item If $(A_i,E_i)$ is illfounded, then $F(i)$ is an infinite descending sequence in $E_i$. 
\end{itemize}
\end{definition}

In the context of $V=L$, Axiom $\beta$ is the restriction of Strong Axiom $\beta$ to singletons. 

\begin{theorem}\label{TheoremStrong}
Let $M$ be a transitive set satisfying $V = L$. Then, the following are equivalent:
\begin{enumerate}
\item $M \models$ Axiom $\beta$.
\item $M \models$ Strong Axiom $\beta$.
\end{enumerate}
\end{theorem}

Note that if $L_\alpha\models$``all sets are countable'', then $L_\alpha$ satisfies strong axiom $\beta$ if and only if it is a model of $\Pi^1_1$-comprehension, so Theorem~\ref{TheoremStrong} generalizes the aforementioned fact that a model $L_\alpha$ that satisfies ``all sets are countable'', satisfies Axiom~$\beta$ if and only if it is a limit of admissible ordinals. 

Strong Axiom $\beta$ can also be regarded as a weak version of $\Sigma_1$-collection for transitive collapses. This has the following consequence:
\begin{definition}
A transitive model $M$ of $V=L$ is called \textit{rank-bounded admissible} if it satisfies the following schema of \textit{rank-bounded collection} for $\Sigma_1$ formulas $\phi$:
\begin{align*}
\exists A\, \forall x\in a\, \exists \ell \in A\, \exists \alpha\, \exists y \in L_\alpha\,  
&\big(\mathsf{wo}(\ell) \wedge \alpha<\text{lth}(\ell) \wedge \phi(x,y)\big)  \to \exists b\, \forall x\in a\, \exists y\in b\, \phi(x,y)
\end{align*}
\end{definition}

Rank-bounded collection asserts that instances of collection hold if we are able to produce wellorders whose length bound levels of $L$ containing witnesses for the $\Sigma_1$ formula. 

\begin{corollary}\label{CorollaryRBA}
Suppose that a transitive~$M$ is a $\beta$-model of $V = L$. Then~$M$ is rank-bounded admissible.
\end{corollary}

\section{Proof of the theorems}
\subsection{Preliminaries}

We work with G\"odel's constructible hierarchy $L$ and its initial segments $L_\alpha$. The \textit{axiom} $V = L$ asserts that every set $x$ belongs to some model of the form $L_\alpha$. A transitive set~$M$ satsifies $V=L$ if and only if $M = L_\alpha$ for some~$\alpha$. 

A wellfounded relation is a binary relation such that every nonempty subset of its domain has a minimal element. Under the Axiom of Choice (and thus in models of $V = L$), this is equivalent to the usual definition in terms of infinite descending sequences. 
For further background on wellfounded relations and Axiom~$\beta$, we refer the reader to Barwise \cite{Ba75}, Jensen \cite{Je72}, Kanamori \cite{Ka08}, Sacks \cite{Sa90}, or Simpson \cite{Simpson}.

If $(A,E)$ is a wellfounded relation, a \textit{rank function} for $E$ is a function $r\colon A \to\mathsf{Ord}$ such that $xEy$ implies $r(y) < r(x)$. The {rank} of~$E$ is the least ordinal~$\delta$ such that there is a rank function $r\colon A\to \delta$. We will make use of the following fact:

\begin{lemma} \label{lem:building_collapsing_functions_in_L}
    Let $\alpha$ be an ordinal, and let $(A,E)\in L_\alpha$ be a wellfounded relation of rank~$\gamma$. Then the (unique) collapse function for~$E$ is an element of $L_{\gamma+\delta+1}$. 
\end{lemma}

The idea is that the recursive construction of the collapse function can be carried out step-by-step along the levels of the constructible hierarchy; at every step~$\beta$, the restriction of the collapse function to elements of rank $<\beta$ is definable over $L_{\alpha+\beta}$. 

For applications of this fact, recall that an ordinal $\alpha$ is \emph{additively indecomposable} if for all $\beta, \gamma<\alpha$, $\beta+\gamma<\alpha$. Thus, if $\alpha$ is additively indecomposable and $(A,E)\in L_\alpha$ is a wellfounded relation of rank $<\alpha$, then the collapse function for~$E$ is an element of~$L_\alpha$. In particular, if $\ell\in L_\alpha$ is an ordering of ordertype $<\alpha$, then the unique isomorphism between~$\ell$ and its ordertype is in~$L_\alpha$. 





Before proving the main theorem, we shall make an observation on an equivalent formulations of Axiom~$\beta$. 

\begin{lemma}\label{LemmaBetaEquiv}
Suppose $M$ is a transitive set satisfying $V = L$. Then, the following are equivalent:
\begin{enumerate}
\item $M$ satisfies ``every wellordering is isomorphic to an ordinal,'' and
\item $M$ satisfies Axiom $\beta$. 
\end{enumerate}
\end{lemma}
\proof
Suppose that $M=L_\alpha$ satisfies ``every wellordering is isomorphic to an ordinal''. We first observe that~$\alpha$ is additively indecomposable: for all $\gamma<\alpha$, $L_\alpha$ contains a linear ordering isomorphic to $\gamma+\gamma$, and so $\gamma+\gamma<\alpha$. To see that $L_\alpha$ satisfies Axiom $\beta$, let $(A,E)\in L_\alpha$, and suppose that~$L_\alpha$ thinks that~$E$ is well-founded. 

 By Lemma~\ref{lem:building_collapsing_functions_in_L}, it suffices to show that~$E$ is wellfounded (in~$V$) and has rank smaller than~$\alpha$. To do so, let $T$ be the tree of all descending sequences through $E$ and let $<_L$ denote G\"odel's constructibility order. Then $T\in L_\alpha$. We define a Kleene-Brouwer order on $T$ by setting $x <_{KB(T)} y$ if and only if $y <_{T} x$ or if, letting $i$ be least such that $x(i) \neq y(i)$, we have $x(i) <_L y(i)$. Then, $KB(T)\in L_\alpha$, and $L_\alpha$ thinks that $KB(T)$ is wellfounded: if $\{x_i:i\in\mathbb{N}\}\in L_\alpha$ were an infinite descending sequence through $KB(T)$, then let $\hat T$ be the (countable) subtree of $T$ obtained by closing $\{x_i:i\in\mathbb{N}\}$ downwards. Then $\hat T\in L_\alpha$,  is finitely branching but infinite, and thus has an infinite branch by K\"onig's lemma. K\"onig's lemma holds in every $L_\delta$ for $\delta$ limit, as it is provable in $\mathsf{ACA}_0$ (see Simpson \cite{Simpson}). 

By hypothesis, let $f\in L_\alpha$ be an isomorphism from $KB(T)$ to an ordinal $\gamma$. This shows that $KB(T)$ is a wellordering (in~$V$), and so that~$E$ is wellfounded (in~$V$).  In fact, the rank of~$E$ is bounded by the ordertype of $KB(T)$, and so is smaller than~$\alpha$, as required. 
\endproof

We remark that Lemma~\ref{LemmaBetaEquiv} implies the following. 
\begin{lemma} \label{lem:dual_nature_of_beta}
    Suppose $M$ is a transitive set satisfying $V = L$. Then $M$ satisfies Axiom~$\beta$ if and only if the following both hold:
    \begin{enumerate}
        \item For any wellfounded linear ordering $K\in M$, the order type of $K$ is an ordinal in~$M$; and
        \item $M$ correctly computes wellfoundedness of linear orderings: for any linear ordering $K$ in~$M$, $K$ is wellfounded if and only if $M\models$``$K$ is wellfounded''.
    \end{enumerate}
\end{lemma} 

Both parts will play a role in the proof of the main theorem.


Before proceeding, we make a few simple observations concerning effective cardinals made in \cite{AgSigma04}. First, every admissible ordinal is an effective cardinal. Second, every effective cardinal is additively indecomposable (and multiplicatively indecomposable); this follows easily, since if $\ell$ is $\eta_\alpha$-r.e.\ then so is some copy of $\ell\cdot \ell$. It follows that if $\ell$ is $\eta_{\alpha}$-r.e.\ and is wellfounded, then the isomorphism between~$\ell$ and its ordertype is in $L_{\eta_{\alpha+1}}$. Third, every illfounded $\eta_\alpha$-r.e.~linear order~$\ell$ has an infinite descending sequence definable over $L_{\eta_{\alpha+1}}$. This is because the wellfounded part of~$\ell$ (its longest wellfounded initial segment) has ordertype $\le \eta_{\alpha+1}$, as every proper initial segment of the wellfounded part is principal, and so also $\eta_\alpha$-r.e. Thus, for all $x\in \ell$, $\ell(<x)$ is wellfounded if and only if $L_{\eta_{\alpha+1}}$ believes that $\ell(<x)$ is wellfounded; so the wellfounded part of~$\ell$ is definable over $L_{\eta_{\alpha+1}}$.

\subsection{Proof of Theorem \ref{TheoremStrong} from Theorem \ref{TheoremMain}}

The easy direction of Theorem~\ref{TheoremMain}, and the deduction of Theorem \ref{TheoremStrong} from Theorem \ref{TheoremMain}, follow from:

\begin{proposition} \label{prop:easy_direction}
    Suppose that~$\delta$ is the limit of effective cardinals. Then $L_\delta$ satisfies strong Axiom~$\beta$. 
\end{proposition}

\begin{proof}
    The argument of Lemma~\ref{LemmaBetaEquiv} shows, that it suffices to prove that if $\{\ell_i\,;\, i\in I\}$ is a family of linear orderings in $L_\delta$, then there is a function~$F$ in $L_\delta$ such that if $\ell_i$ is a well-ordering, then $F(i)$ is the isomorphism between $\ell_i$ and an ordinal; and if $\ell_i$ is illfounded, then $F(i)$ is an infinite descending sequence in~$\ell_i$. 

    Write $\delta = \eta_\lambda$, where $\lambda$ is a limit ordinal. Working in $L_\delta$, let $\{\ell_i\,:\, i\in I\}$ be a family of linear orderings. There is some $\alpha<\lambda$ such that $\{\ell_i\} \in L_{\eta_\alpha}$. Thus, each $\ell_i$ is $\eta_\alpha$-r.e.\ (using itself as a parameter). If $\ell_i$ is well-founded, then its ordertype is bounded below $\eta_{\alpha+1}$; since $\eta_{\alpha+1}$ is additively indecomposable, the unique isomorphism between~$\ell_i$ and its ordertype is an element of $L_{\eta_{\alpha+1}}$. On the other hand, if $\ell_i$ is ill-founded, then as observed above, an infinite descending sequence in~$\ell_i$ can be found in $L_{\eta_{\alpha+1}+1}$. Thus, a function as required can be found in $L_{\eta_{\alpha+1}+2}$. 
\end{proof}

Theorem \ref{TheoremStrong} follows from Theorem \ref{TheoremMain} and Proposition~\ref{prop:easy_direction}.

\subsection{Proof of Theorem \ref{TheoremMain}} One direction of Theorem~\ref{TheoremMain} follows from Propositon~\ref{prop:easy_direction}, since strong Axiom~$\beta$ implies Axiom~$\beta$.

For the harder direction, suppose that $L_\gamma$ satisfies Axiom~$\beta$. By Lemma~\ref{lem:dual_nature_of_beta}, $L_\gamma$ computes wellfoundedness correctly. We first observe that~$\gamma$ must be an effective cardinal. Otherwise, let $\eta_\alpha$ be the largest effective cardinal smaller than $\gamma$. By definition, there is an $\eta_\alpha$-r.e.~wellorder of length $\gamma$, and $L_\gamma$ cannot have an isomorphism between it and some ordinal. Thus, to finish the proof, it suffices to show that no model of the form $L_{\eta_{\alpha+1}}$ is a $\beta$-model. Towards a contradiction, suppose that $L_{\eta_{\alpha+1}}$ is a $\beta$-model. 

We first observe that $L_{\eta_{\alpha+1}}$ believes that there is a greatest cardinal, and that this cardinal is $\le \eta_\alpha$. For no $\gamma > \eta_\alpha$ can be a cardinal of $L_{\eta_{\alpha+1}}$: such~$\gamma$ is isomorphic to an $\eta_\alpha$-r.e.\ linear ordering~$\ell$; the unique isomorphism from~$\ell$ to~$\gamma$ is in particular a bijection between $\eta_\alpha$ and~$\gamma$, and is in $L_{\eta_{\alpha+1}}$ as mentioned above. 

Let~$\lambda$ be such that $L_{\eta_{\alpha+1}} \models$ ``$\lambda$ is the largest cardinal.'' 

\begin{lemma} \label{lem:xi_is_good}
    For all sufficiently large $\xi<\eta_{\alpha+1}$, $\lambda$ is the greatest cardinal of~$L_\xi$.
\end{lemma}

\begin{proof}
    Let $\xi<\eta_{\alpha+1}$ be any ordinal such that in $L_\xi$, there is a bijection between $\lambda$ and $\eta_\alpha$. Thus, in $L_\xi$, there are no cardinals between $\lambda$ and $\eta_\alpha$. No ordinal $\beta\in (\eta_\alpha,\eta_{\alpha+1})$ is admissible, and so cannot be a cardinal of any~$L_\delta$. Hence, $\lambda$ is the greatest cardinal of~$L_\xi$ for any such~$\xi$. 
\end{proof}

We shall have to distinguish among three cases.\\

\noindent \textsc{Case I}: $\lambda = \omega$. By Lemma~\ref{lem:xi_is_good}, let $\eta_\alpha < \xi < \eta_{\alpha+1}$ be large enough such that every set is countable in $L_\xi$. 
Since $L_{\xi+1}$ knows that $L_\xi$ is countable, there is an $L_\xi$-definable bijection between~$\xi$ and~$\omega$, and so there is some real $x\in L_{\xi+1}$ that computes a copy of~$\xi$. 

By a well-known theorem of Kleene, there is an $x$-recursive linear order $\prec$ which is illfounded but has no infinite descending sequences in $L_{\omega_1^x}[x]$ (see Harrison \cite{Ha68}), where $\omega_1^x$ denotes the least $x$-admissible ordinal. Since $x\in L_{\eta_{\alpha+1}}$, we have $\prec\in L_{\eta_{\alpha+1}}$ as well. Since $L_{\eta_{\alpha+1}}$ is a $\beta$-model, such a descending sequence belongs to $L_{\eta_{\alpha+1}}$, so we must have $\omega_1^x < \eta_{\alpha+1}$. Since $x$ computes~$\xi$, we have $\omega_1^x>\xi$, so $\eta_\alpha < \omega_1^x < \eta_{\alpha+1}$. But as observed above, there are no admissible ordinals between $\eta_\alpha$ and $\eta_{\alpha+1}$. \\


\noindent \textsc{Case II}: $\cof(\lambda)^{L_{\eta_{\alpha+1}}} > \omega$. 
We first observe that if $A\subseteq \lambda$, $A\in L_{\eta_{\alpha+1}}$, and $L_{\eta_{\alpha+1}}\models$``$A$ is countable'', then $A\in L_\lambda$. To see this, first observe that since $\cof(\lambda)^{L_{\eta_{\alpha+1}}}>\omega$, such a set~$A$ must be bounded below~$\lambda$; let $\gamma = \sup A$. 

Now let~$\zeta$ be the least such that $A \in L_{\zeta+1}$, so $\zeta < \eta_{\alpha+1}$. Thus, we have 
\[\mathcal{P}(\gamma) \cap L_{\zeta+1} \neq \mathcal{P}(\gamma) \cap L_{\zeta}.\]
According to a classical result of Jensen \cite{Je72} (generalizing a result of Marek and Srebrny \cite{MaSr74}), a bijection between $\gamma$ and $\zeta$ is definable over $L_\zeta$ whenever this occurs, so $ = |\zeta|^{L_{\eta_{\alpha+1}}} = |\gamma|^{L_{\eta_{\alpha+1}}} < \lambda$; since~$\lambda$ is a cardinal of $L_{\eta_{\alpha+1}}$, $\zeta<\lambda$, as required. 

Let $\xi<\eta_{\alpha+1}$ be large enough so that $\eta_\alpha <\xi$ and~$\lambda$ is the largest cardinal of $L_\xi$. We claim that such~$\xi$ computes wellfoundedness correctly: for every linear ordering $\ell\in L_\xi$, $\ell$ is wellfouded if and only if $L_\xi\models$``$\ell$ is wellfounded''. To see this, let $\ell\in L_\xi$ be an illfounded linear ordering. Since $\lambda$ is the greatest cardinal of~$L_\xi$, there is an isomorphism in $L_\xi$ between~$\ell$ and a linear ordering $\ell'$ of a subset of~$\lambda$; it suffices to show that $L_\xi$ knows that $\ell'$ is illfounded. By the assumption that $L_{\eta_{\alpha+1}}$ satisfies Axiom~$\beta$, there is an infinite descending sequence $\vec x = (x_n\,:\, n< \omega)$ in $\ell'$ that is an element of $L_{\eta_{\alpha+1}}$. Letting $A = \left\{ (n,x_n) \,:\,  n<\omega \right\}$, we have $A\subseteq \omega\times \lambda$, $A\in L_{\eta_{\alpha+1}}$, and $L_{\eta_{\alpha+1}}\models$``$A$ is countable''. As observed above, this implies that $A\in L_\lambda$, so $A\in L_\xi$, so $L_\xi\models$``$\ell'$ is illfounded'', as required. 

Let~$K$ be the sum of all well-orderings in $L_\xi$, themselves ordered by the canonical wellordering $<_L$ of~$L$. Then a copy of $K$ is definable over $L_\xi$, so is an element of $L_{\eta_{\alpha+1}}$. But since $L_\xi$ contains all $\eta_{\alpha}$-r.e.\ linear orderings, the ordertype of~$K$ is at least $\eta_{\alpha+1}$. That is, there is a wellordering in $L_{\eta_{\alpha+1}}$ whose ordertype is not below $\eta_{\alpha+1}$; this contradicts the assumption that $L_{\eta_{\alpha+1}}$ satisfies Axiom~$\beta$. \\

\noindent \textsc{Case III}: $
\cof(\lambda)^{L_{\eta_{\alpha+1}}} = \omega$ and $\omega<\lambda$. 

Let $\xi<\eta_{\alpha+1}$ be large enough so that $\eta_\alpha \leq \xi$, the largest cardinal in $L_\xi$ is $\lambda$, and $\cof(\lambda)^{L_\xi} = \omega$. 
As in case~II, we shall define a linear ordering of ordertype $\eta_{\alpha+1}$ over $L_\xi$, contradicting the assumption that $L_{\eta_{\alpha+1}}$ satisfies Axiom~$\beta$. 


Let $(\ell_e\,:\, e<\eta_\alpha)$ be a uniform list of all $\eta_\alpha$-r.e.\ linear orderings. For each~$e$, we will construct trees~$T_e$ and~$S_e$. Fix some $e<\eta_\alpha$. 

\begin{lemma}
There is a tree $T_e \in L_\xi$ such that $T_e$ is wellfounded if and only if $\ell_e$ is wellfounded, in which case the rank of~$T_e$ is at least the ordertype of~$\ell_e$. 
\end{lemma}
\proof
Let $T_e$ be the tree of all descending sequences through $\ell_e$. Clearly $T_e$ is wellfounded if and only if $\ell_e$ is. It is easy to verify directly by induction that the rank of $T_e$ below a node $x$ is at least the ordertype of $x$ in $\ell_e$.
\endproof

\begin{lemma} \label{lem:S_e}
There is a $\xi$-recursive tree $S_e$ such that $S_e$ is wellfounded if and only if $\ell_e$ is illfounded. 
\end{lemma}
\proof 
$S_e$ will be, in a certain sense, the tree of attempts to construct a model of set theory extending $L_\xi$ and satisfying ``there is an isomorphism between $\ell_e$ and an ordinal.'' Intuitively, the tree will be wellfounded precisely if such a model does not exist in $L_{\eta_{\alpha+1}}$, and this will happen if and only if $\ell_e$ is illfounded.

To define $S_e$, let $\mathcal{L} \in L_\xi$ be the language of set theory extended by constants $\{d_i: i\leq\eta_\alpha\}$. 
The constants $d_i$ will be used to name ordinals $i\leq\eta_\alpha$. 
We also fix a $\Sigma_1$ formula~$\psi$ that defines the sequence $(\ell_e)$ in $L_\xi$ with parameter $\eta_\alpha$, and so in every $L_\gamma$, $\gamma\ge \xi$; that is, for all $e<\eta_\alpha$, $L_\gamma\models \psi(\eta_\alpha,e,x)$ if and only if $x = \ell_e$. This allows us to express $x=\ell_{d_e}$ in the language~$\mathcal{L}$. 

Let $(\lambda_n\,:\, n<\omega)\in L_\xi$ be increasing and cofinal in~$\lambda$. For each~$n$, let $\mathcal{L}_n\subseteq \mathcal{L}$ be the language of set theory extended by the constants $\{d_i\,:\, i\in \lambda_n \cup \{e,\eta_\alpha\}\}$. 


Nodes in $S_e$ at level $n$ are pairs $(T, f)\in L_\xi$ such that:
\begin{enumerate}
\item\label{DefTreeClauseTheory} $T$ is a complete and consistent $\mathcal{L}_n$ theory, containing the following axioms:
\begin{enumerate}
\item $\mathsf{KP}$$-$collection, i.e., extensionality, pairing, union, infinity, $\Sigma_0$-separation, and full foundation;
\item $V = L$;
\item ``$\mathsf{Ord}$ is additively indecomposable'';
\item ``$d_{\eta_\alpha}$ is the largest effective cardinal''; and 
\item ``there exists an ordinal isomorphic to $\ell_{d_{e}}$.''
\end{enumerate}
\item\label{DefTreeClauseEmbed} For any $i,j\in \lambda_n \cup \{e, \eta_\alpha\}$, the sentence $d_i\in \mathsf{Ord}$ is in~$T$, and the sentence $d_i<d_j$ is in~$T$ if and only if $i<j$. 

\item\label{DefTreeClausePromise} $f$ maps to each sentence $\sigma = \exists! x\, (\phi(x) \wedge x \in d_{\eta_\alpha})$ in $T$ a natural number $f(\sigma) \in \mathbb{N}$. If $f(\sigma) < n$, then $\phi(d_i) \in T$ for some $i \in \lambda_n \cup \{e,\eta_\alpha\}$. 
\end{enumerate}
The ordering of $S_e$ is given by $(T,f) < (T', f')$ if $T \subset T'$ and $f \subset f'$.

Clause \eqref{DefTreeClausePromise} covers sentences $\sigma$ asserting that some ordinal $x < \eta_\alpha$ has a property $\phi$. It makes a ``promise'' that this ordinal will be considered at some later stage $f(\sigma)$, and at that stage, a specific witness $i < \eta_\alpha$ is added to the theory $T$. As the ordering of $S_e$ is extension, promises made along a branch must eventually be kept as one extends the theory.

The definition of~$S_e$ ensures that it is $\xi$-recursive. 


\begin{claim}
Suppose $\ell_e$ is wellfounded. Then $S_e$ is illfounded. 
\end{claim}
\proof
Since $L_{\eta_{\alpha+1}}$ satisfies Axiom $\beta$, the ordertype of~$\ell_e$ is below $\eta_{\alpha+1}$. Since~$\eta_{\alpha+1}$ is multiplicatively indecomposable, there is some additively indecomposable $\gamma<\eta_{\alpha+1}$ such that the isomorphism between $\ell_e$ and its ordertype is in $L_\gamma$.

Let $T^*$ be the theory of $L_{\gamma}$ in the language $\mathcal{L}$, in which every constant $d_i$ is interpreted as $i$. Then $T^* \in L_{\eta_{\alpha+1}}$. Thus, we may define a node $(T,f)$ of level $n$ in $S_e$ as follows: $T$ is the restriction of~$T^*$ to $\mathcal{L}_n$-sentences. For every sentence of the form $\sigma = \exists!x\, (\phi_\sigma(x) \wedge x<d_{\eta_\alpha})$ in~$T$, let~$i_\sigma$ be least such that $L_{\gamma}\models \phi_\sigma(i_\sigma)$. We define $f(\sigma)$ to be the least $m$ such that $i_\sigma\in \lambda_m\cup \{e,\eta_\alpha\}$.


The pair $(T,f)$ satisfies conditions~(1), (2) and~(3) above; for~(3), note that if $f(\sigma)<n$ then by definition of~$f$, $\phi(d_{i_\sigma})\in A_n$, and since $L_\gamma$ satisfies that sentence, $\phi_{d_{i_\sigma}}\in T$. Hence, to show that $(T,f)\in S_e$, it remains to show that $(T,f)\in L_\xi$. 

Clearly, $(T,f) \in L_{\eta_{\alpha+1}}$ and $|T|^{L_{\eta_{\alpha+1}}} = |\mathcal{L}_n|^{L_{\eta_{\alpha+1}}} = \lambda_n$. Further, both $T$ and $f$ can be coded as subsets of $\lambda_n$ in $L_{\eta_{\alpha+1}}$. The ``immediate GCH'' due to Jensen used in case~II show that since $\lambda_n<\lambda$ and~$\lambda$ is a cardinal of $L_{\eta_{\alpha+1}}$, every subset of $\lambda_n$ in $L_{\eta_{\alpha+1}}$ is in $L_{\lambda_{n+1}}$, and so in $L_\xi$.

The nodes described for each level~$n$ are compatible with one another and thus determine a branch through $S_e$ which belongs to $L_{\gamma+1}$, and in particular to $L_{\eta_{\alpha+1}}$.
\endproof

\begin{claim}
Suppose $\ell_e$ is illfounded. Then, $S_e$ is wellfounded in $L_{\eta_{\alpha+1}}$.
\end{claim}
\proof
Suppose that $S_e$ is illfounded; we show that $\ell_e$ is wellfounded. By our assumption that $L_{\eta_{\alpha+1}}$ is a $\beta$-model, it is illfounded in $L_{\eta_{\alpha+1}}$; let $b\in L_{\eta_{\alpha+1}}$ be a branch through $S_e$. Then, the first components of elements of $b$ determine a complete and consistent theory $T^*\in L_{\eta_{\alpha+1}}$ in the language $\mathcal{L}$. This theory determines a minimal (term) model $M\in L_{\eta{\alpha+1}}$, as follows: the elements of~$M$ are the logical equivalence classes (modulo~$T^*$) $[\phi]$ of formulas $\phi$  such that the sentence $\exists! x\, \phi(x)$ belongs in $T^*$, with the membership relation given by $[\phi] \in [\psi]$ if and only if the sentence
\[\exists!x\,\phi(x) \wedge \exists!y\,\psi(y) \wedge \exists x\,\exists y\, (\phi(x) \wedge\psi(y) \wedge x\in y)\]
belongs to $T^*$. These sentences are allowed to contain constants $d_i$. To show that $M\models T^*$, we need to check, essentially, the Tarski-Vaught criterion (used in the usual Henkin construction): if $T^*$ says that $\exists x \,\theta(x)$ for some formula~$\theta$, then there is some element $\phi$ of the term model that such $T^*$ says that $\theta([\phi])$ holds, meaning that $T^*$ states that $\exists x\,(\phi(x)\land \theta(x))$. Fix such~$\theta$.



The theory $T^*$ states that $V=L$ and that $d_{\eta_\alpha}$ is the largest effective cardinal. Hence, it states that there is some $y<d_{\eta_\alpha}$ such that $\ell_y$ is isomorphic to an ordinal $\gamma$ such that some $x\in L_\gamma$ satisfies~$\theta$. Composing with the canonical bijection between $\gamma$ and~$L_\gamma$, let~$w$ name the canonical map from $d_{\eta_\alpha}$ onto~$L_\gamma$, so $z=w^{-1}(x)< d_{\eta_\alpha}$. Since $y$ and~$z$ are below $d_{\eta_{\alpha}}$, $T^*$ states that they are equal to some $d_i$  and~$d_i$ for some $i,j<\eta_\alpha$, and so to some elements of~$M$. 


Now, $M$ contains a copy of $\eta_\alpha+1$ in its ordinals, as given by the interpretation of the constants $d_i$, by \eqref{DefTreeClauseEmbed}. Moreover, every ordinal $y < \eta_\alpha$ in $M$ is formally of the form 
\[\exists!x\, (\phi(x) \wedge x \in \Ord \wedge x \in d_{\eta_\alpha})\]
and thus by \eqref{DefTreeClausePromise} the mapping $f$ forces $T^*$ to satisfy $y = d_i$ for some $i<\eta_\alpha$. It follows that $\eta_\alpha$ belongs to the wellfounded part of $M$.

Thus, $M$ is a model of $V= L$ extending $L_{\eta_{\alpha}+1}$. If $M$ is illfounded, its wellfounded part must be admissible and thus it must extend $L_{\eta_{\alpha+1}}$. Note that the argument that the wellfounded part of~$M$ is admissible does not require that~$M$ is a model of $\mathsf{KP}$: let $\gamma$ be the wellfounded part of $M$. If~$\gamma$ is not admissible, by Jensen \cite{Je72}, there is a total, cofinal $\Sigma_1^{L_\gamma}$ mapping from some $\delta<\gamma$ to $\gamma$. Let $\phi(\cdot,\cdot, p)$ be a formula defining such a mapping from some parameter $p < \gamma$. Working in $L_w^{M}$ with $w$ in the non-standard part, let $A$ be the set of pairs $(x,y)$ such that $\phi(x,y,p)$ and $x<\delta$. Then, $w\setminus \text{range}(A)$ has no least element, contradicting foundation. This proves that the wellfounded part of $M$ is admissible if $M$ is illfounded. 

However, $M\in L_\beta$ for some $\beta<\eta_{\alpha+1}$. If $M$ is illfounded, then as its well founded part is at least $\eta_{\alpha+1}$, from~$M$ and a single element of~$M$ we can, in $L_\beta$, define $L_{\beta+1}$, and so the full elementary theory of~$L_\beta$ (with parameters). This contradicts Tarski's theorem on the undefinability of truth. 


Thus, $M$ is wellfounded. However, $M$ believes that $\ell_e$ is isomorphic to an ordinal by \eqref{DefTreeClauseTheory} and hence $\ell_e$ really is isomorphic to an ordinal, so is wellfounded, as was required to show. 
\endproof
With the preceding two claims, the proof of Lemma~\ref{lem:S_e} is complete.
\endproof

Continuing with the proof of the theorem, and fixing an $\eta_\alpha$-r.e.~linear ordering $\ell_e$  and its index $e$, we define a tree $Q_e$ by combining $T_e$ and $S_e$. Nodes in $Q_e$ are pairs $(a,b)$ where $a \in T_e$ and $b \in S_e$. The ordering is given by $(a,b) <_{Q_e} (a',b')$ if $a <_{T_e} a'$ and $b <_{S_e} b'$. As one of $T_e$ or $S_e$ is wellfounded regardless of what $e$ is, $Q_e$ is wellfounded. 
\begin{claim}
Suppose $\ell_e$ is wellfounded. Then, the rank of $Q_e$ is at least the length of $\ell_e$.
\end{claim}
\proof
Suppose $\ell_e$ is wellfounded and let $B$ be an infinite branch through $S_e$. Then, the subtree of $Q_e$ whose second coordinates are initial segments of $B$ is isomorphic to $T_e$.
\endproof

Let $Q$ be the tree defined as follows: nodes of level $1$ in $Q$ are indices $e<\eta_\alpha$. Above a node $e$, $Q$ is a copy of $Q_e$. The map $e\mapsto T_e$ is $\xi$-recursive, and the trees~$S_e$ are $\xi$-recursive uniformly in~$e$, and so~$Q$ is $\xi$-recursive; in particular, $Q\in L_{\eta_{\alpha+1}}$. Since each~$Q_e$ is wellfounded, so is~$Q$, and its rank is at least $\eta_{\alpha+1}$, as for each $\gamma<\eta_{\alpha+1}$ there is an $\eta_{\alpha}$-r.e.~linear ordering $\ell_e$ of length greater than $\gamma$, and the corresponding $T_e$, and so~$Q_e$, thus has rank greater than $\gamma$. This shows that the wellfounded tree~$Q$ does not have a rank function in~$L_{\eta_{\alpha+1}}$, contradicting the assumption that it is a $\beta$-model.


This completes the argument for case~III, and so the proof of Theorem~\ref{TheoremMain}.

\bigskip
\paragraph{\textbf{Acknowledgements}}
The work of J.P.A.~was partially supported by the Austrian Science Foundation (FWF) through grants 10.55776/EFP2661725, 10.55776/PAT2264325, and 10.55776/STA139. The authors would like to thank the Erwin Schr\"odinger Institute in Vienna for their support through the thematic program ``Reverse Mathematics'' in 2025. 

\bibliographystyle{abbrv}
\bibliography{References}

\end{document}